\documentclass[11pt,letterpaper,reqno]{amsart}

\usepackage[T1]{fontenc}
\usepackage{lmodern}
\usepackage{amsmath,amssymb}
\usepackage{microtype}
\usepackage[letterpaper,textwidth=6.28in,textheight=8.7in,centering]{geometry}
\usepackage{hyperref}
\usepackage{bookmark}
\hypersetup{
  hidelinks,
  pdftitle={LU factorization criterion via rank profile matrices},
  pdfauthor={Pavel Okunev},
  pdfkeywords={LU factorization, rank profile matrix, partial permutation matrix}
}

\DeclareMathOperator{\rank}{rank}
\newtheorem{theorem}{Theorem}
\newtheorem{lemma}[theorem]{Lemma}
\newtheorem{corollary}[theorem]{Corollary}
\theoremstyle{definition}
\newtheorem*{definition}{Definition}
\theoremstyle{remark}
\newtheorem*{remark}{Remark}

\title{LU factorization criterion via rank profile matrices}
\author{Pavel Okunev}
\date{December 17, 2026}
\thanks{\emailaddrname\/:\space\href{mailto:pavelokunev@hotmail.com}{\texttt{pavelokunev@hotmail.com}}\nopunct}

\begin{document}
\raggedbottom
\setlength{\emergencystretch}{1.5em}
\hyphenation{determined}
\setlength{\skip\footins}{15pt plus 2pt minus 2pt}

\pdfbookmark[1]{Abstract}{abstract}
\begin{abstract}
We prove that an \(n\times n\) matrix over a field admits an LU factorization
if and only if, for each \(1\le k\le n\), the union of the first \(k\) rows and
the first \(k\) columns of its rank profile matrix contains at most
\(k\) ones. We recover the Johnson--Okunev rank criterion as a corollary.
\end{abstract}

\maketitle
\pagestyle{plain}

\section{Introduction}\label{sect:1}

Let \(F\) be a field. We say that \(A\in M_n(F)\) admits an \emph{LU factorization}
if \(A=LU\) for some lower triangular \(L\in M_n(F)\)
and upper triangular \(U\in M_n(F)\). Neither factor is required to be invertible.

For a nonsingular matrix, an LU factorization exists if and only if every
leading principal submatrix is nonsingular.
In this paper, we characterize the existence of an LU factorization
for a matrix of arbitrary rank in terms of the positions of the ones
in its rank profile matrix.
Let \(R\) be the rank profile matrix of \(A\). We prove that \(A\) admits
an LU factorization if and only if, for~each
\(1\le k\le n\), the union of the first~\(k\) rows and the first~\(k\)
columns of \(R\) contains at most \(k\) ones.

Our proof consists of two steps. First, we reduce the problem of
factoring \(A\) to that of factoring its rank profile matrix \(R\).
We then prove the criterion for \(R\).
The proof of sufficiency gives an explicit construction of the~factors.
Finally, we show that the left-hand side of each rank inequality
of Johnson and Okunev~\cite{JO,OJ} counts precisely the ones in the
corresponding union of rows and columns of \(R\). We thus recover
the rank criterion as a corollary.

\section{The rank profile matrix}\label{sect:2}

For \(X\in M_n(F)\), let \(X_{pq}\) denote its leading \(p\times q\) submatrix.

\begin{definition}
A \emph{partial permutation matrix} is a matrix with entries in
\(\{0,1\}\) and at most one nonzero entry in each row and each column
(cf.~\cite[Definition~3.2.5, p.~165]{HJ}).
\end{definition}

\begin{definition}
A partial permutation matrix \(R\in M_n(F)\) is a \emph{rank profile
matrix} of~\(A\in M_n(F)\)~if
\begin{equation}\label{eq:profile}
   \rank R_{pq}=\rank A_{pq}\qquad(1\le p,q\le n).
\end{equation}
\end{definition}

\begin{lemma}\label{lem:reduction}
\bookmark[level=2,dest=theorem.1]{Lemma 1}
Every matrix \(A\in M_n(F)\) has a unique rank profile matrix
\(R\)~\cite[Theorem~3]{DPS}. Moreover, there exist an invertible
lower triangular matrix \(S\) and an invertible upper triangular
matrix \(T\) such that \(R=SAT\) (cf.~\cite[Theorem~2.1(a)]{Sz}).
\end{lemma}

\begin{proof}
Consider the rows of \(A\) in order from top to bottom, skipping any
row that is zero when reached. In the current row, take the leftmost
nonzero entry as the pivot and scale the row to make the pivot \(1\).
Use this row to clear the entries below the pivot, then use the pivot
column to clear the entries to its right.

Before each pivot is chosen, every earlier row is zero or a standard basis
vector whose \(1\) is the only nonzero entry in its column. Hence the
current row vanishes in all earlier pivot columns, and the new pivot
column vanishes in all earlier rows. The operations leave the earlier
rows and pivot columns unchanged.

The resulting matrix \(R\) is a partial permutation matrix. Apart from
scaling, each operation adds a multiple of an earlier row or column to a
later one. Hence \(R=SAT\), where \(S\) is an invertible lower triangular
matrix and \(T\) is an invertible upper triangular matrix. By triangularity,
\[
   R_{pq}=S_{pp}A_{pq}T_{qq}\qquad(1\le p,q\le n).
\]
Since \(S_{pp}\) and \(T_{qq}\) are invertible, \(R\) satisfies~\eqref{eq:profile}.

To prove uniqueness, let \(R=[r_{ij}]\) be any rank profile matrix of~\(A\). Every submatrix of \(R\)
has rank equal to its number of ones, since its nonzero rows are
distinct standard basis vectors. It follows from~\eqref{eq:profile},
by inclusion--exclusion, that
\[
  r_{ij}=\rank A_{ij}-\rank A_{i-1,j}-\rank A_{i,j-1}+\rank A_{i-1,j-1},
\]
where we adopt the convention that
\(\rank A_{0j}=\rank A_{i0}=0\). Hence \(R\) is uniquely determined~by~\(A\).
\end{proof}

\begin{lemma}\label{lem:equivalence}
\bookmark[level=2,dest=theorem.2]{Lemma 2}
Let \(R\) be the rank profile matrix of \(A\in M_n(F)\). Then \(A\)
admits an LU factorization if and only if \(R\) does.
\end{lemma}

\begin{proof}
Let \(S,T\) be as in Lemma~\ref{lem:reduction}. An LU factorization
\(A=LU\) gives \(R=(SL)(UT)\). Conversely, an LU factorization
\(R=LU\) gives
\(A=(S^{-1}L)(UT^{-1})\), where \(S^{-1}\) is lower triangular
and \(T^{-1}\) is upper triangular.
\end{proof}

\section{The LU factorization criterion}\label{sect:3}

\begin{theorem}\label{thm:count}
\bookmark[level=2,dest=theorem.3]{Theorem 3}
Let \(R\) be the rank profile matrix of \(A\in M_n(F)\). Then \(A\)
admits an LU factorization if and only if, for each \(1\le k\le n\),
the union of the first \(k\) rows and the first \(k\) columns of \(R\)
contains at most \(k\) ones.
\end{theorem}

\begin{proof}
By Lemma~\ref{lem:equivalence}, it suffices to consider \(R\).
Observe that \(R\) admits an LU factorization if and only if it
can be written as
\[
   R=\sum_{t=1}^{n}x_t y_t^{T},
\]
where \(x_t,y_t\in F^n\) are column vectors whose first \(t-1\) entries
are zero. Indeed, \(x_t\) and \(y_t^T\) are the \(t\)th column of \(L\)
and the \(t\)th row of \(U\), respectively.

\smallskip
\noindent\pdfbookmark[3]{Necessity}{nes}%
\emph{Necessity.}\quad Fix \(k\) and suppose that the union of the first
\(k\) rows and the first \(k\) columns of \(R\) contains \(m\) ones.
Only the first \(k\) summands contribute to entries in this union. Let
\[
   B=\sum_{t=1}^{k}x_t y_t^{T}.
\]

The rows and columns containing these ones determine a nonsingular
\(m\times m\) submatrix of \(B\). Indeed, each of these ones is the only
nonzero entry in its row or its column, so the determinant has exactly
one nonzero term. Hence
\[
   m\le \rank B\le k.
\]

\newpage
\noindent\pdfbookmark[3]{Sufficiency}{suff}%
\emph{Sufficiency.}\quad Suppose the stated condition holds.
If \(R=0\), the assertion is immediate.

Otherwise, number the ones of \(R\) consecutively in the order in which
they first appear in the union of the first \(k\) rows and the first \(k\)
columns as \(k\) increases from \(1\) to \(n\), breaking ties arbitrarily.

By hypothesis, at most \(k\) ones have been numbered by step~\(k\).
Since the \(t\)th one, occupying position \((i_t,j_t)\), first appears
at step~\(\min\{i_t,j_t\}\), we have
\[
   t\le \min\{i_t,j_t\}.
\]
With \(e_i\) denoting the standard basis vectors, we have
\[
   R=\sum_{t=1}^{r}e_{i_t}e_{j_t}^{T},
\]
where \(r\) is the number of ones of \(R\).

Since the first \(t-1\) entries of both \(e_{i_t}\) and \(e_{j_t}\)
are zero, this is the required representation, with the remaining
summands taken to be zero.
\end{proof}

\medskip
\begin{remark}
The triangular factors of \(R\) constructed above are themselves
partial permutation matrices, each with exactly \(r\) ones.

Indeed, taking \(x_t=y_t=0\) for \(t>r\), we have
\begin{align*}
   L&=\begin{bmatrix}
       e_{i_1}&\cdots&e_{i_r}&0&\cdots&0
   \end{bmatrix},\\
   U&=\begin{bmatrix}
       e_{j_1}&\cdots&e_{j_r}&0&\cdots&0
   \end{bmatrix}^{T}.
\end{align*}
Since the ones of \(R\) lie in distinct rows and distinct columns,
the nonzero columns of \(L\) are distinct standard basis vectors,
as are the nonzero rows of \(U\).
\end{remark}

\medskip
\noindent We now recover the rank criterion of Johnson and Okunev.

\begin{corollary}[Johnson--Okunev {\cite{JO,OJ}}]\label{cor:rank}
\bookmark[level=2,dest=theorem.4]{Corollary 4}
For \(A\in M_n(F)\), an LU factorization exists if~and~only~if
\[
 \rank A_{kn}+\rank A_{nk}-\rank A_{kk}\le k
 \qquad(1\le k\le n).
\]
\end{corollary}
\begin{proof}
Let \(R\) be the rank profile matrix of \(A\). For \(1\le k\le n\), let
\(m\) be the number of ones in the union of the first \(k\) rows and the
first \(k\) columns of \(R\). The ones contained in both
\(R_{kn}\) and \(R_{nk}\) are precisely those in \(R_{kk}\). By
inclusion--exclusion and~\eqref{eq:profile},
\begin{align*}
 m&=\rank R_{kn}+\rank R_{nk}-\rank R_{kk}\\
       &=\rank A_{kn}+\rank A_{nk}-\rank A_{kk}.
\end{align*}
The assertion follows from Theorem~\ref{thm:count}.
\end{proof}

\newpage
\section{Related work}\label{sect:4}

Darve~\cite{Darve} gives a criterion for LU factorization
in terms of nullities and provides a constructive proof.
Other work considers variants of LU factorization and extensions
to more general algebraic settings. Cohen~\cite{Coh} considers block LU factorizations
in which neither \(L\) nor \(U\) is required to be invertible.
Bueno and Johnson~\cite{BJ} investigate quasi-LU factorizations
of nonsingular matrices. Putcha~\cite{Put}
studies LU factorization in reductive monoids.

Dumas, Pernet, and Sultan~\cite{DPS} study the
computation of the rank profile matrix and its relation to the
generalized Bruhat decomposition.

\section*{Acknowledgment}

The author is deeply grateful to
Professor Charles~R. Johnson, his mentor during the Research
Experiences for Undergraduates program at the College of William
and Mary, for introducing him to the problem of determining which
matrices admit an LU factorization.

\section*{Use of AI}

The author used ChatGPT (OpenAI) in developing the proof.
Both ChatGPT and Claude (Anthropic) were used in preparing the manuscript.
The author takes full responsibility
for the contents of this paper.

\medskip


\begin{thebibliography}{9}
\setlength{\itemsep}{5pt}

\bibitem{BJ}
M. I. Bueno and C. R. Johnson,
\href{https://doi.org/10.1016/j.laa.2007.06.023}{\emph{Minimum deviation, quasi-LU factorization of nonsingular matrices}},
Linear Algebra Appl. \textbf{427} (2007), 99--118.

\bibitem{Coh}
N. Cohen,
\href{https://doi.org/10.1007/978-3-030-11614-9_4}{\emph{Block triangular matrices in Banach space: minimal completions and factorability}},
in \emph{Interpolation and Realization Theory with Applications to Control Theory}
(V. Bolotnikov, S. ter Horst, A. Ran, and V. Vinnikov, eds.),
Oper. Theory Adv. Appl. \textbf{272}, Birkh\"auser, Cham, 2019, 71--98.

\bibitem{Darve}
E. Darve,
\emph{Necessary and sufficient conditions for the existence of an LU factorization for general rank deficient matrices},
\href{https://arxiv.org/abs/2601.07791}{\mbox{arXiv:2601.07791}} (2026).

\bibitem{DPS}
J.-G. Dumas, C. Pernet, and Z. Sultan,
\href{https://doi.org/10.1016/j.jsc.2016.11.011}{\emph{Fast computation of the rank profile matrix and the generalized Bruhat decomposition}},
\mbox{J. Symbolic Comput.} \textbf{83} (2017), 187--210. \href{https://arxiv.org/abs/1601.01798}{\mbox{arXiv:1601.01798}}.

\bibitem{HJ}
R. A. Horn and C. R. Johnson,
\href{https://doi.org/10.1017/CBO9780511840371}{\emph{Topics in Matrix Analysis}},
Cambridge University Press, Cambridge,~1991.

\bibitem{JO}
C. R. Johnson and P. Okunev,
\href{https://doi.org/10.1007/s43036-024-00400-2}{\emph{Characterization of the existence of an \(L\)-\(U\) factorization}},
Adv. Oper. Theory \textbf{10} (2025), Article~50.

\bibitem{OJ}
P. Okunev and C. R. Johnson,
\emph{Necessary and sufficient conditions for existence of the LU factorization of an arbitrary matrix},
\href{https://arxiv.org/abs/math/0506382}{\mbox{arXiv:math/0506382}} (2005).

\bibitem{Put}
M. S. Putcha,
\href{https://doi.org/10.1090/S0002-9939-02-06515-2}{\emph{Big cells and LU factorization in reductive monoids}},
Proc. Amer. Math. Soc. \textbf{130} (2002), 3507--3513.

\bibitem{Sz}
F. Szechtman,
\href{https://ftp.gwdg.de/pub/EMIS/journals/ELA/ela-articles/articles/vol16_pp325-333.pdf}{\emph{Equivalence and congruence of matrices under the action of standard parabolic subgroups}},
Electron. J. Linear Algebra \textbf{16} (2007), 325--333.
\end{thebibliography}
\end{document}